\documentclass[preprint,12pt]{elsarticle}

\usepackage{amssymb}

\usepackage{array}
\usepackage{multirow}

\usepackage{latexsym}
\usepackage{amsmath}
\usepackage{mathrsfs}
\usepackage[mathscr]{euscript}
\usepackage{graphicx}
\usepackage{url}
\usepackage{upgreek}
\usepackage{microtype}
\usepackage{stmaryrd}
\usepackage{mathtools}
\usepackage{xcolor}
\usepackage{caption}
\usepackage[all]{xy}
\usepackage[margin=1in]{geometry}
\usepackage{epsfig}
\usepackage{pgf,tikz}
\usepackage{multicol}
\usepackage{pgfplots}

\DeclareMathOperator{\Occ}{Occ}

\usepackage{amsthm}

\usepackage{hyperref}
\usepackage{algpseudocode}
\usepackage{algorithm}

\newtheorem{theorem}{Theorem}[section]
\newtheorem{lemma}[theorem]{Lemma}
\newtheorem{proposition}[theorem]{Proposition}
\newtheorem{remark}[theorem]{Remark}

\newtheorem{definition}[theorem]{Definition}

\newtheorem{example}[theorem]{Example}

\allowdisplaybreaks

\begin{document}

\begin{frontmatter}

\title{Square length of words and periodicity}


\author[lab1]{Anuran Maity}
\ead{anuran.maity@gmail.com}


\address[lab1]{Department of Mathematics and Statistics,
	 University of Winnipeg, Winnipeg, Canada}

\begin{abstract} 
A piece is a letter or a square $XX$, where $X$ is a nonempty word.
The square length of a finite word is the minimum number of pieces in
a factorization of the word into pieces. 
We prove that
the square lengths of the factors of an infinite word are
uniformly bounded if and only if the word is ultimately periodic.

\end{abstract}

\end{frontmatter}

\section{Introduction}

When do local constraints on an infinite word force it to be ultimately periodic? This question has been studied extensively in combinatorics on words (see the survey \cite{lothaire2002algebraic}, Chap. 8).
We call an infinite word \textit{ultimately periodic} if it can be written as $xy^\omega$ for finite words $x,y$ with $y$ nonempty. Otherwise, we call it \textit{aperiodic}.

A fundamental result in this direction was conjectured by J. Shallit and proved by Mignosi et al. \cite{mignosi1998periodicity}, states that an infinite word is ultimately periodic if and only if every sufficiently long prefix has a suffix of exponent at least $\varphi + 1=\varphi^2$, where $\varphi=(1+\sqrt{5})/2$ is the golden ratio.
Karhum\"aki et al. \cite{karhumaki2002locally} considered the same situation, but with an additional condition imposed on the length of the repetitions in question.
They call an infinite word is \emph{$(\rho, l)$-repetitive}   where  $\rho>1$ is real and $l \geq 1$ is an integer, if every sufficiently long prefix has a nonempty suffix of the form $u^\sigma$ with $|u| \leq l$ and $\sigma \geq \rho$. They proved that every $(2,4)$-repetitive word is ultimately periodic. Also, they showed the existence of aperiodic $(2, 5)$-repetitive sequence and proved that every $(\rho,5)$-repetitive word is ultimately periodic
when $\rho>2$.
Saari \cite{saari2010everywhere} considered repetitions beginning at each position. A \textit{square} is a word $xx$ with $x$ nonempty.
It is \textit{minimal} if none of its proper prefixes is a square.
Saari proved that if a square begins at every position of an infinite word $w$ and there are at most five distinct minimal squares in $w$, then $w$ is ultimately periodic. The bound five is sharp. 
Cassaigne et al. \cite{cassaigne2017cyclic} introduced \textit{cyclic complexity} as an alternative approach to studying global regularities in infinite words. For an infinite word $w$, its cyclic complexity $c_w(n)$ counts the number of distinct conjugacy classes represented by its factors of length $n$. They proved that an infinite word is ultimately periodic if and only if it has bounded cyclic complexity.
\textit{Lyndon words} over a totally ordered alphabet are primitive words that are the lexicographically smallest in their conjugacy classes. Saari \cite{saari2014lyndon} showed that a recurrent infinite word $x$ is aperiodic if and only if $\mathcal L_x(n) \geq \mathcal L_f(n)$ for all $n \geq 1$,
where $f$ is the Fibonacci infinite word and $\mathcal L_x(n)$ is the number of Lyndon factors of $x$ of length at most $n$.
An \textit{anti-power} of order $r$ is a concatenation of $r$ pairwise
distinct blocks of the same length. Fici et al. \cite{fici2018anti} proved that every infinite word
avoiding anti-powers of order three is ultimately periodic, while
there exist some aperiodic words that avoid anti-powers of order four. 
The \textit{palindromic length} of a nonempty finite word $u$, $\textup{PL}(u)$, is the least positive integer $k$ for which $u=p_1 p_2 \cdots p_k$, where each $p_i$ is a nonempty palindrome.
In 2013, Frid et al. \cite{frid2013palindromic} conjectured that an infinite word is ultimately periodic whenever the
palindromic lengths of its finite factors are uniformly bounded.
Recently, Rukavicka \cite{rukavicka2026palindromic} proved this conjecture.

Motivated by the palindromic length problem, Prof. Svetlana Puzynina suggested, in a personal communication in 2024, introducing an analogous notion for squares. Since a single letter cannot be expressed as a product of squares, we allow each piece to be either a single letter or a square. The \textit{square length} of a nonempty
finite word $u$, denoted by $\textup{SL}(u)$, is defined as the least
positive integer $n$ such that
$u=v_1v_2\cdots v_n$,
where each $v_i$ is a piece. For the empty word $\lambda$, we set
$\textup{SL}(\lambda)=0$.
Prof. Puzynina posed the following question.
\begin{quote}
\textit{Let $w$ be an infinite word. If there exists a positive
integer $P$ such that $\textup{SL}(u)\leq P$ for every finite
factor $u$ of $w$, must $w$ be ultimately periodic?}
\end{quote}
In this paper, we answer this question and prove that an infinite word is ultimately
periodic if and only if the square lengths of its finite factors
are uniformly bounded.

The idea of the proof is as follows. Let $w$ be an infinite word whose factors have bounded square length. We first show that $w$ has a recurrent suffix $z$ (Lemma \ref{recurrent_suffix}). 
We then fix a factor $u$ of $z$ and study the complete returns to $u$. A counting argument shows that some factor of $z$ is always followed by $u$, and that some factor of $z$ is always preceded by $u$ whenever there is enough room on its left (Lemmas \ref{lem:repeat}--\ref{lem:neighbors}). We use this to control what comes after a long square (Lemmas \ref{lem:context} and \ref{Occ_u_after long square}). Finally, if $z$ were not ultimately periodic, then $z$ would have factors of arbitrarily large square length (Proposition \ref{main}), which is a contradiction.

The paper is organized as follows. Section \ref{basic_def} contains the basic definitions. In Section \ref{setup}, we state the main theorem and prove its easy direction. In Section \ref{final_pr}, we prove the converse.


\section{Basic definitions and notation}\label{basic_def}

In this section, we introduce the necessary definitions and notation. 
An \textit{alphabet} $\Sigma$ is a set of letters. 
A finite (resp., infinite) \textit{word} $w=w_0 w_1 w_2 \cdots$ over  $\Sigma$ is a finite (resp., infinite) sequence of symbols from $\Sigma$. 
We let $\textup{Alph}(w)$ denote the set of letters of $w$.
For a finite word $w$, its \textit{length} is denoted by $|w|$. 
We let $\lambda$ denote the \textit{empty word}, and we set by convention $|\lambda|=0$. 
The set of all finite words over $\Sigma$ is denoted by $\Sigma^*$; the set of all non-empty finite words over $\Sigma$ is denoted by $\Sigma^+=\Sigma^*\setminus \{\lambda\}$, and the set of all words of length $n$ over $\Sigma$ is denoted by $\Sigma^n$. 
Let $w$ be a finite or infinite word. For integers $i,j$ satisfying
$0 \leq i \leq j$, with the additional condition that $j\leq |w|$
if $w$ is finite, we write $ w[i,j) = w_i w_{i+1} \cdots w_{j-1}$
to denote the \textit{factor} of $w$ of length $j-i$ occurring
at position $i$. In particular, $w[i,i)=\lambda$.
If $w$ is infinite, we write $w[i, \infty) = w_i w_{i+1} \cdots $ for the suffix of $w$ starting at position $i$.
The set of all factors of $w$ is denoted by $\textup{Fac}(w)$. Also, the set of all factors of $w$ of length $N$ is denoted by $\textup{Fac}_N(w)$.
A square is a word of the form $XX$ where $X$ is nonempty. The word $X$ is called the root of the square.

If there exists an integer $k\geq 1$ such that for each $i$ ($i< |w| - k$ if $w$ is finite) the equality $w_i = w_{k+i}$ holds, then $k$ is called a \textit{period} of $w$. 
A word $u$ is a conjugate of a word $v$ if $u= pq$ and $v=qp$ for some words $p, q$.
An infinite word $w$ is \emph{ultimately
periodic} if $w=xy^\omega=xyyy\cdots$ for finite $x,y$ with $y\ne \lambda $.
An infinite word is \emph{recurrent} if every finite factor occurs infinitely often.

\section{Square length}\label{setup}

A \emph{piece} is a letter or a square $XX$ with nonempty root $X$.
\begin{definition}
The \textit{square length} of a nonempty
finite word $u$, denoted by $\textup{SL}(u)$, is defined as the least
positive integer $n$ such that
$u=v_1v_2\cdots v_n$,
where each $v_i$ is a piece. For the empty word $\lambda$, we set
$\textup{SL}(\lambda)=0$.
\end{definition}

\begin{example} 
Consider $w=001011$. Then $\textup{SL}(w)=3$, as witnessed by $0\cdot(01)^2\cdot1$.
The two halves $001$ and $011$ differ, ruling out one piece. 
A two-piece factorization of a word of length six would have to split
it into squares of lengths two and four in some order. Neither
$00\mid1011$ nor $0010\mid11$ works. 
\end{example}

Concatenating optimal factorizations of two words gives the following.
\begin{remark}
Consider $v, v' \in \Sigma^*$. Then
    $\textup{SL}(vv') \leq \textup{SL}(v) + \textup{SL}(v')$.
\end{remark}

Our main objective in this paper is to prove the following theorem:
\begin{theorem}\label{Main_theorem}
Let $w$ be an infinite word over an alphabet $\Sigma$. Then the following statements are equivalent:
\begin{enumerate}
    \item $w$  is ultimately periodic.
    \item There exists a positive integer $P$ such that $\textup{SL}(u) \leq P$ for every finite factor  $u$ of $w$. 
\end{enumerate}
\end{theorem}

The implication $(1) \implies (2)$ is straightforward, and we prove it
first.



\begin{proposition}\label{firstpart}
    Let $w$ be an ultimately periodic infinite word. Then there exists a positive integer $P$ such that $\textup{SL}(u) \leq P$ for every finite factor  $u$ of $w$. 
\end{proposition}
\begin{proof}
    Suppose that $w=xy^\omega$, where $x\in\Sigma^*$ and $y\in\Sigma^+$. Put $t=|y|$.
    Let $u$ be an arbitrary factor of $w$. Then $u$ has one of the following forms: $\alpha$, $x' y^i y'$ and $Y^jY'$ where $i, j \geq 0$, $\alpha$ is a factor of $x$, $x'$ is a nonempty suffix of $x$, $y'$ is a prefix of $y$, $Y$ is a conjugate of $y$, and $Y'$ is a prefix of $Y$.

    When $u=\alpha$, then $\textup{SL}(u) \leq |x|$.

    When $u= x' y^i y'$, then $\textup{SL}(u) \leq \textup{SL}(x') + \textup{SL}(y^i) + \textup{SL}(y') \leq |x| + (1 + |y|) + |y|=1+|x|+2t$.

    When $u= Y^j Y'$, then $\textup{SL}(u) \leq \textup{SL}(Y^j) + \textup{SL}(Y') \leq 1 + |Y| + |Y|=1+2t$.

    Taking $P=1+|x|+2t$ completes the proof.
\end{proof}

In the next section, we prove the converse of Proposition \ref{firstpart}, which completes the proof of Theorem \ref{Main_theorem}.

\section{Infinite words with bounded square length}\label{final_pr}
Let $w$ be an infinite word with bounded  square length, i.e.,
for a fixed integer $P \geq 1$, $\textup{SL}(v) \leq P$
for all $v\in \textup{Fac}(w)$.
We retain this hypothesis throughout the section. 

\subsection{Recurrent Suffix}

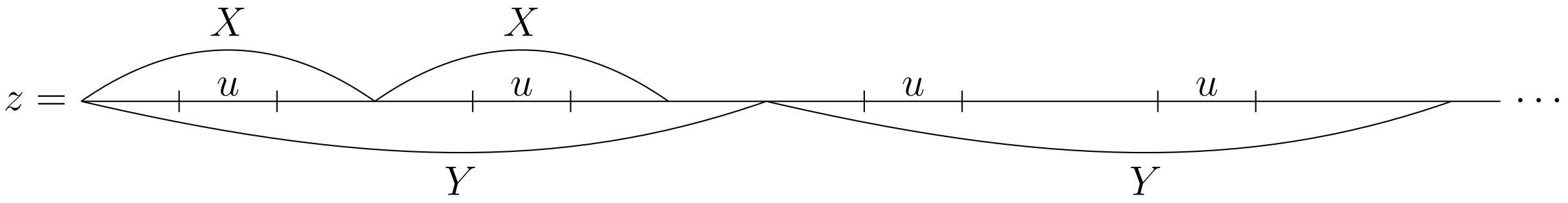
\begin{figure}[htbp]
\centering
\begin{tikzpicture}[x=1cm,y=1cm,>=stealth]

    \node[left] at (0,0) {$z=$};
    \draw (0,0) -- (14.5,0);
    \node[right] at (14.5,0) {$\cdots$};

    \foreach \x in {1,2,4,5,8,9,11,12}
        \draw (\x,-0.11)--(\x,0.11);

    \draw[] (0,0) .. controls (1,0.7) and (2,0.7) .. (3,0) node[midway,above] {$X$};
    \draw[] (3,0) .. controls (4,0.7) and (5,0.7) .. (6,0) node[midway,above] {$X$};

    \draw[] (0,0) .. controls (3,-0.7) and (5,-0.7) .. (7,0) node[midway,below] {$Y$};
    \draw[] (7,0) .. controls (10,-0.7) and (12,-0.7) .. (14,0) node[midway,below] {$Y$};

    \foreach \x in {1.5,4.5,8.5,11.5}
        \node at (\x,.15) {$u$};

\end{tikzpicture}

\caption{Factor $u$ occurs in $z$ infinitely often.}
\label{z_recurrence}
\end{figure}

\begin{lemma}\label{recurrent_suffix}
    There exists a recurrent suffix of $w$.
\end{lemma}
\begin{proof}
    Choose the least integer $p$ for which some suffix $z$ of $w$ has infinitely many distinct prefixes of square length at most $p$.  Such a $p$ exists, since $\textup{SL}(v) \leq P$ for all $v\in \textup{Fac}(w)$.
    For each of these nonempty prefixes, choose a factorization into at most $p$ pieces. 
    Suppose that the lengths of the first pieces are bounded. 
    Then there exists some length $d$ such that infinitely many of the chosen factorizations have a first piece of length $d$.
    Removing the first piece from those factorizations would leave infinitely many distinct prefixes of the same suffix $z[d,\infty)$, each of square length at most $p-1$. This contradicts the minimality of $p$ over all suffixes.

    Thus $z$ begins with squares $XX$ of unbounded root length, since only squares can be arbitrarily long pieces.
    Then any factor of $z$ occurs infinitely often (see Figure \ref{z_recurrence}).
    Therefore $z$ is recurrent.
\end{proof}

\subsection{The return sequence}
From now on, $z$ denotes a fixed recurrent suffix of $w$.
Consider $u\in \textup{Fac}(z)$ with $|u| = \ell \geq 1$.
A \emph{complete return to $u$} is a word which 
begins and ends with $u$ and has exactly two occurrences of $u$ (the
occurrences of $u$ may overlap). 
For example, the word $ababa$ is a complete return to $aba$.
 Since $z$ is recurrent, $u$ occurs infinitely many times in $z$. List all the starting positions of $u$ in $z$ in increasing order as $i_0,i_1,\cdots$.
Write $r_j$ for the symbol representing the complete return
$z[i_j,i_{j+1}+\ell)$. These $r_j$ are called the return symbols.
Equal returns receive equal symbols, and different returns receive different symbols. This gives the \emph{return sequence} $$ R_u=r_0r_1r_2\cdots .$$

Since $z$ is recurrent, $R_u$ is also recurrent.
For a return symbol $r$, let $\pi(r)$ be its word with the final $u$
removed. 
Then $\pi(r_j)=z[i_j,i_{j+1})$. Since $i_j < i_{j+1}$, $\pi(r_j)$  is nonempty. For a nonempty
block $B=r_s\cdots r_{t-1}$, define
\begin{equation}\label{generate_B}
 \langle B \rangle =\pi(r_s)\cdots\pi(r_{t-1})u=z[i_s,i_t+\ell).
\end{equation}

The block $B$ determines $\langle B \rangle$. Conversely, $\langle B \rangle$ determines $B$, because the occurrences 
of $u$ in $\langle B \rangle$ start exactly at $0,i_{s+1}-i_s,\ldots,i_t-i_s$. Indeed, any additional start would also occur between $i_s$ and $i_t$ in $z$. Reading the complete returns between consecutive starts recovers $B$.
Thus $B$ starts at $s$ in $R_u$ exactly when $\langle B \rangle$ starts at $i_s$ in $z$, and every occurrence of $\langle B \rangle$ arises this way.
If $BC$ occurs at $s$ and $c=|C|$, then $\langle B \rangle$ is a prefix of $ \langle BC \rangle$ and
\[
                  |\langle BC \rangle|-|\langle B \rangle|=i_{t+c}-i_t\ge c.
\]
Thus, each new return symbol contributes at least one letter on the right.
Likewise $\langle CB \rangle$ extends $\langle B \rangle$ on the left by at least $|C|$
letters whenever $CB$ occurs.

We now show that every sufficiently long block of $R_u$ contains a long repeated block. 
\begin{lemma}\label{lem:repeat}
For every $n\ge1$, each block of $R_u$ of length $N=2P(n+1)\ell$
contains two disjoint occurrences of a common block of length $n\ell$.
\end{lemma}
\begin{proof}
Consider a block $B = r_s \cdots r_{s+N-1}$ of length $N$ where $s \geq 0$.
Since $\textup{SL}(v) \leq P$ for all $v \in Fac(w)$, the factor $z[i_s,i_{s+N})$ can be factored into at most $P$ pieces. 

Now, each of the starting positions $i_s, \ldots, i_{s+N-1}$ of $u$ lies on some piece. By the pigeonhole principle, there exists a piece that contains at least $\frac{N}{P} =2(n+1)\ell$ starting positions of $u$. This piece must be a square, say $YY$, as a single letter contains at most one starting position and $2(n+1)\ell \geq 4$.
Now, the number of $u$ that start in one half of $YY$ and extend beyond that half is at most $\ell -1$. The two
copies of $Y$ contain equal numbers of wholly contained occurrences
of $u$. Hence each half contains at least
\[
             \frac{2(n+1)\ell-2(\ell-1)}{2}=n\ell+1
\]
occurrences of $u$. They are consecutive in $z$ as well, since a start between two of them would also fit inside the half. 
The first $n\ell+1$ occurrences of $u$ in each half give $n\ell$ complete returns words. Identical halves give identical returns in the same order, and the sets of starting positions are disjoint.


\end{proof}


For a nonempty block $B$ of $R_u$, put
\[
\begin{aligned}
 \mathcal E_R(B)&=\{ C \in \textup{Fac}(R_u):|C|=\ell, BC\in \textup{Fac}(R_u)\},\\
 \mathcal E_L(B)&=\{C \in \textup{Fac}(R_u):|C|=\ell, CB\in \textup{Fac}(R_u)\}.
\end{aligned}
\]
Since $R_u$ is recurrent, both sets are always nonempty. 
We use this to find a block of $R_u$ that can be
continued in only one way on each side.


\begin{lemma}\label{lem:unique}
There exists a nonempty block $B$ of $R_u$ such that
$$ |\mathcal E_L(B)|=|\mathcal E_R(B)|=1 .$$
\end{lemma}
\begin{proof}
We first prove that there exists a nonempty block which has a unique right extension. 

Suppose
instead that every nonempty block of $R_u$ has at least two right extensions of
length $\ell$. Even the empty word admits at least two choices, since
two extensions of any fixed nonempty block are themselves distinct
length-$\ell$ factors.

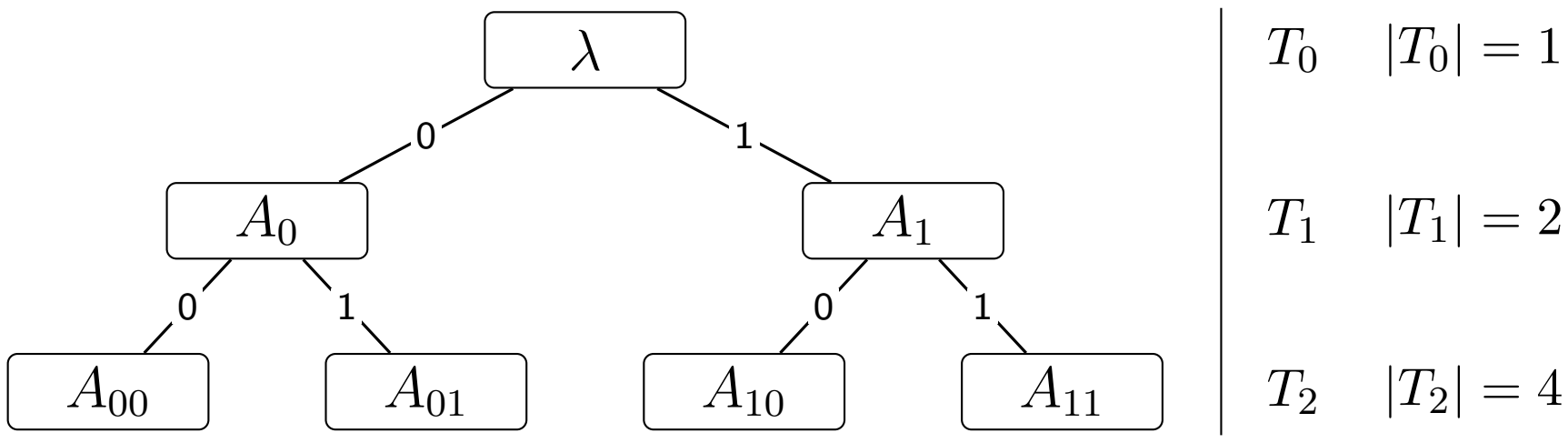
\begin{figure}[htbp]
\centering

\begin{tikzpicture}[
    x=.89cm,y=1.09cm,
    block/.style={
        rounded corners=2pt,
        draw=black,
        fill=white,
        inner sep=2pt,
        minimum height=.55cm,
        minimum width=1.46cm
    },
    edgeword/.style={
        font=\scriptsize\sffamily,
        fill=white,
        inner sep=1pt
    },
    conn/.style={
        draw=black,
        line width=.6pt
    },
    rowlabel/.style={
        font=\small,
        anchor=west
    }
]

\node[block] (root) at (0,0) {$\lambda$};

\foreach \i/\x in {0/-2.6,1/2.6}{
    \node[block] (a\i)
        at (\x,-1.14) {$A_{\i}$};

    \draw[conn] (root)
        -- node[edgeword]{\i} (a\i);
}

\foreach \i/\j/\x in {
    0/0/-3.9,
    0/1/-1.3,
    1/0/1.3,
    1/1/3.9
}{
    \node[block] (a\i\j)
        at (\x,-2.28) {$A_{\i\j}$};

    \draw[conn] (a\i)
        -- node[edgeword]{\j} (a\i\j);
}

\draw (5.20,.28)--(5.20,-2.57);

\foreach \i/\y/\c in {
    0/0/1,
    1/-1.14/2,
    2/-2.28/4
}{
    \node[rowlabel] at (5.41,\y)
        {$T_{\i}$};

    \node[rowlabel] at (6.36,\y)
        {$|T_{\i}|=\c$};
}

\end{tikzpicture}

\caption{The first two steps of the binary tree
construction. For example, the path $01$ gives
$A_{01}=A_0C_1(A_0)$, where $A_0=C_0(\lambda)$.
The four blocks on the last row each have
length $2\ell$.}
\label{fig:extension-tree}
\end{figure}

Fix an integer $n\ge2$, and set $d=2P(n+1)$ and $N=d\ell$.
Start with $T_0=\{ \lambda \}$. For each $h<d$ and each $A\in T_h$, 
select two distinct admissible extensions $C_0(A),C_1(A)$ of length
$\ell$ and put (see Figure \ref{fig:extension-tree})
\[
       T_{h+1}=\{A C_e(A): A\in T_h,\ e\in\{0,1\}\}.
\]
Deleting the last $\ell$ symbols of
a child recovers its parent, and the two children of a given parent are
distinct. Thus $|T_{h+1}|=2|T_h|$. 
This gives
\begin{equation}\label{eq:tree}
         T_d \subseteq \textup{Fac}_N(R_u),\qquad
         2^d = |T_d| \leq |\textup{Fac}_N(R_u)|.
\end{equation}


Now, if $W \in T_d$, then $|W| = 2P(n+1) \ell$. By
Lemma~\ref{lem:repeat}, each $W\in T_d$ contains a pair of disjoint equal blocks of length $n \ell$.
Let $\mathcal D$ denote the set of all pairs $(a,b)$
of integers satisfying
$0\leq a < a+n\ell \leq b < b+n\ell \leq N$,
for which there exists at least one $W\in T_d$
such that $W[a,a+n\ell)=W[b,b+n\ell)$.
For each $(a,b)\in\mathcal D$, define
\[
T(a,b)=\{W\in T_d:
W[a,a+n\ell)=W[b,b+n\ell)\}.
\]

By definition, $T(a,b)\neq\emptyset$ for every
$(a,b)\in\mathcal D$.
Moreover, by Lemma~\ref{lem:repeat},
\[
T_d=\bigcup_{(a,b)\in\mathcal D}T(a,b).
\]
Clearly, $|\mathcal D|\leq N^2$.

\begin{figure}[ht]
\centering
\begin{tikzpicture}[x=1cm,y=1cm,>=stealth]

\draw[thick] (0,0) rectangle (12.2,.8);

\node[left=3pt] at (0,.4) {$W=$};

\foreach \x/\w in {.8/U,6.1/G,11.4/V}
    \node at (\x,.4) {$\w$};

\foreach \x in {3.35,8.85}
    \node[]
        at (\x,.4) {$X$};

\foreach \x/\p in {
    0/0,
    1.6/a,
    5.1/{a+n\ell},
    7.1/b,
    10.6/{b+n\ell},
    12.2/N}
{
    \draw[thick] (\x,0)--(\x,.89);
    \node[anchor=base]
        at (\x,1.04) {$\p$};
}



\foreach \s in {1.6,7.1}
    \draw[thick,decorate,
          decoration={brace,mirror,amplitude=5pt}]
    (\s,-.10)--++(3.5,0)
    node[midway,below=6pt] {$n\ell$};

\end{tikzpicture}

\caption{Two disjoint occurrences of the same block
$X$ of length $n\ell$ in a word $W\in T(a,b)$.
The two occurrences start at positions $a$ and $b$,
respectively, where $a+n\ell\leq b$.}
\label{Important_equal_blocks}
\end{figure}
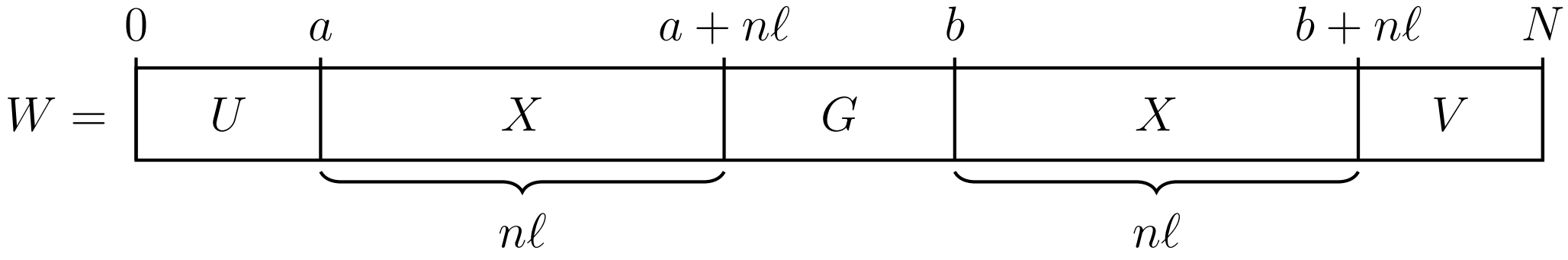




We now bound the cardinality of $T(a,b)$.
Let $W\in T(a,b)$. Then we may write (see Figure \ref{Important_equal_blocks})
$$W=UXGXV,$$
where
\[
\begin{aligned}
U&=W[0,a),\\
X&=W[a,a+n\ell)=W[b,b+n\ell),\\
G&=W[a+n\ell,b),\\
V&=W[b+n\ell,N).
\end{aligned}
\]
In particular, $|X|=n\ell$ and
$|G|=b-a-n\ell\geq 0$.
The words $U,G,V$ may be empty.

Recall that each step in the construction of the binary tree adds exactly $\ell$ symbols. More precisely, for $0\leq h<d$, the $(h+1)$-st step determines the symbols of $W$ in the interval $J_h=[h\ell,(h+1)\ell)$.
We call this step a complete step inside the second occurrence of $X$ if  $ J_h\subseteq[b,b+n\ell)$.

We claim that each such complete step admits at
most one of the two selected choices that can lead
to a word belonging to $T(a,b)$.

Indeed, suppose that $J_h \subseteq [b,b+n\ell)$
and put $\Delta=b-a$.
Since the two occurrences of $X$ are equal, we have
$W[h\ell,(h+1)\ell) = W[h\ell-\Delta,(h+1)\ell-\Delta)$.
Moreover, $[h\ell-\Delta,(h+1)\ell-\Delta)
 \subseteq [a,a+n\ell)$.
Since $ a+n\ell\leq b\leq h\ell$, 
the entire first occurrence of $X$ has already
been constructed before the $(h+1)$-st step.
Consequently, the symbols that must be added at
this step are uniquely determined by the prefix
already constructed.



We next count the number of complete steps contained
in the second occurrence of $X$.

Write
\[
                 b=m\ell+r,
                 \qquad 0\leq r<\ell.
\]

If $r=0$, then the second occurrence of $X$
begins at a step boundary and contains exactly
$n$ complete steps, namely
\[
                 J_m,J_{m+1},\ldots,J_{m+n-1}.
\]

If $r\neq 0$, then the second occurrence of $X$ begins inside $J_m$ and ends inside $J_{m+n}$. The two partial steps at its ends contribute $\ell-r$ and $r$ symbols, respectively. Thus the number of symbols belonging to complete steps is $ n\ell-(\ell-r)-r=(n-1)\ell$.
Consequently, the second occurrence of $X$ contains exactly $n-1$ complete steps, namely $ J_{m+1},\ldots,J_{m+n-1}$.

Hence, in either case, the second occurrence of
$X$ contains at least $n-1$ complete steps.
Since $a$ and $b$ are fixed, these complete steps
occur at the same levels of the binary tree for
every word belonging to $T(a,b)$.

Consider the subtree consisting of all paths
leading to leaves belonging to $T(a,b)$.
At each of these $n-1$ levels, every node has at
most one child in this subtree.
At each of the remaining $d-(n-1)$ levels,
every node has at most two children.
Therefore,
\[
       |T(a,b)|
       \leq 1^{n-1}2^{d-(n-1)}
       =2^{d-(n-1)}.
\]

By Lemma~\ref{lem:repeat}, the sets $T(a,b)$ cover $T_d$. They may
overlap, but there are at most $N^2$ admissible pairs of positions.
Combining this cover with~\eqref{eq:tree} gives
\[
  2^d=|T_d|\leq \sum_{(a,b) \in \mathcal D}|T(a,b)| \leq |\mathcal{D}|~  2^{d-(n-1)}  \leq N^2 ~ 2^{d-(n-1)}.
\]
Substituting $N=2P(n+1)\ell$, we have  $$2^{n-1}\le 4P^2\ell^2(n+1)^2$$
for every $n\ge2$, which is not true for sufficiently large $n$ as $P, \ell$ are fixed. Therefore, our assumption was wrong.
Hence a block $B_R$ with a unique right extension exists.


Similarly, one can show that some $B_L$ has a unique left extension.

By recurrence take an occurrence of $B_L$ followed by a disjoint
occurrence of $B_R$. Then $B_L G' B_R$ is a factor of $R_u$ for some $G'$.
Every left extension of $B = B_L G' B_R$ is a left extension of $B_L$,
and every right extension of $B$ is a right extension of $B_R$.
Both sets are nonempty, so both are singletons, i.e., $ |\mathcal E_L(B)|=|\mathcal E_R(B)|=1$.

\end{proof}


\subsection{Forced neighbors}

Lemma \ref{lem:unique} gives the uniqueness in the return sequence $R_u$. The next lemma shows that, for every nonempty factor $u$ of $z$, some factor of $z$ is always followed by $u$, and some factor of $z$ is always preceded by $u$ whenever there is enough room on its left.



\begin{lemma}\label{lem:neighbors}
For every nonempty $u \in \textup{Fac}(z)$, there exist nonempty factors $X,Y$
of $z$ such that 
\begin{enumerate}
\item every occurrence of $X$ is immediately followed by $u$,
\item every occurrence of $Y$ starting at a position at least $|u|$ 
is immediately preceded by $u$. 
\end{enumerate}
\end{lemma}
\begin{proof}
Put $\ell=|u|$. Choose a single block $B$ as in Lemma~\ref{lem:unique},
and let 
$C_-$ and $C_+$   
be its unique left and right extensions of
$\ell$ return symbols. Set $H= \langle B \rangle$.


Every occurrence of $H$ in $z$ identifies an occurrence of $B$ by
\eqref{generate_B}, so it continues through the same word $\langle {BC_+} \rangle$.
The added return symbols contribute at least $\ell$ new letters after $H$. Since
$\langle BC_+ \rangle$ ends with $u$, its last copy of $u$ lies wholly in the
new part. For a fixed, possibly empty word $G_+$ we have
$$ \langle {BC_+} \rangle =\underbrace{H G_+}_{X} ~ u .$$
Therefore, $u$ occurs immediately after every occurrence of $X=HG_+$.

The added return symbols now contribute at least $\ell$ letters before $H$.
The enlarged word begins with $u$, so for some $G_-$ we have
$$\langle {C_-B} \rangle=u\,\underbrace{G_-H}_{Y}.$$
Every occurrence of $H$ with at least $\ell$ preceding return symbols
is preceded by $uG_-$. Near the beginning of $z$ there might be
$\ell$ preceding letters but too few preceding returns. To include such
positions, take any factor $tY=tG_-H$ with $|t|=\ell$. By recurrence
this entire factor occurs arbitrarily far out. At a late occurrence, the
$H$ at its end has the required preceding returns, giving $tG_-=uG_-$.
Cancelling $G_-$ gives $t=u$.
\end{proof}

We now show how to extend a word while retaining a prescribed factor
on its left. For finite words $T,E$, we write $T\preceq E$ if $T$ is a
prefix of $E$, allowing equality. We then call $E$ an extension of $T$.

\begin{lemma}\label{lem:context}
Suppose $ST\in \textup{Fac}(z)$ with $S,T\ne \lambda $. Then there is a factor $E$ with
$T\preceq E$ such that each occurrence of $E$ starting at a position
at least $|S|$ is immediately preceded by $S$. In particular, for every
finite word $\alpha$, including $ \lambda $,
\begin{equation}\label{eq:context}
         E\alpha \in \textup{Fac}(z) \Longrightarrow  SE\alpha \in \textup{Fac}(z).
\end{equation}
\end{lemma}
\begin{proof}
Apply Lemma \ref{lem:neighbors}(2) to the whole word $ST$. Then there exists a nonempty word $Y \in \textup{Fac}(z)$ such that every occurrence of $Y$ in $z$ is always preceded by $ST$ whenever there is room. 
Since $z$ is recurrent, $STY$ occurs in $z$.
Put $E=TY$. If $E$ starts at
$i\ge|S|$, then $Y$ starts at $i+|T|\ge |ST|$. Thus the copy of $T$
at $i$ is preceded by $S$. For~\eqref{eq:context}, take a sufficiently
late occurrence of the entire factor $E \alpha$ using recurrence.
\end{proof}


\subsection{Long squares}

The next lemma controls what comes after a long square.
\begin{lemma}\label{Occ_u_after long square}
For every nonempty $u \in \textup{Fac}(z)$, there exist $D \in \textup{Fac}(z)$ with
$u\preceq D$ and integer $M \geq 1$ such that, whenever $D$ starts at $i$ and
$z[i,i+2q)$ is a square with $q\ge M$, the word $u$ starts at $i+2q$.
\end{lemma}
\begin{proof}
See Figure \ref{longsquare}.

By Lemma \ref{lem:neighbors}(1), there exists $L$ in $z$ such that every occurrence of $L$ in $z$ is always followed by $u$. Thus $Lu$ is a factor of $z$.
Apply Lemma~\ref{lem:context} with $S=L$, $T=u$. It gives an extension
$D$ of $u$ forcing $L$ on its left whenever there is room. Let
$M=\max\{|D|,|L|\}$ and put $h=i+q$, $j=i+2q$.

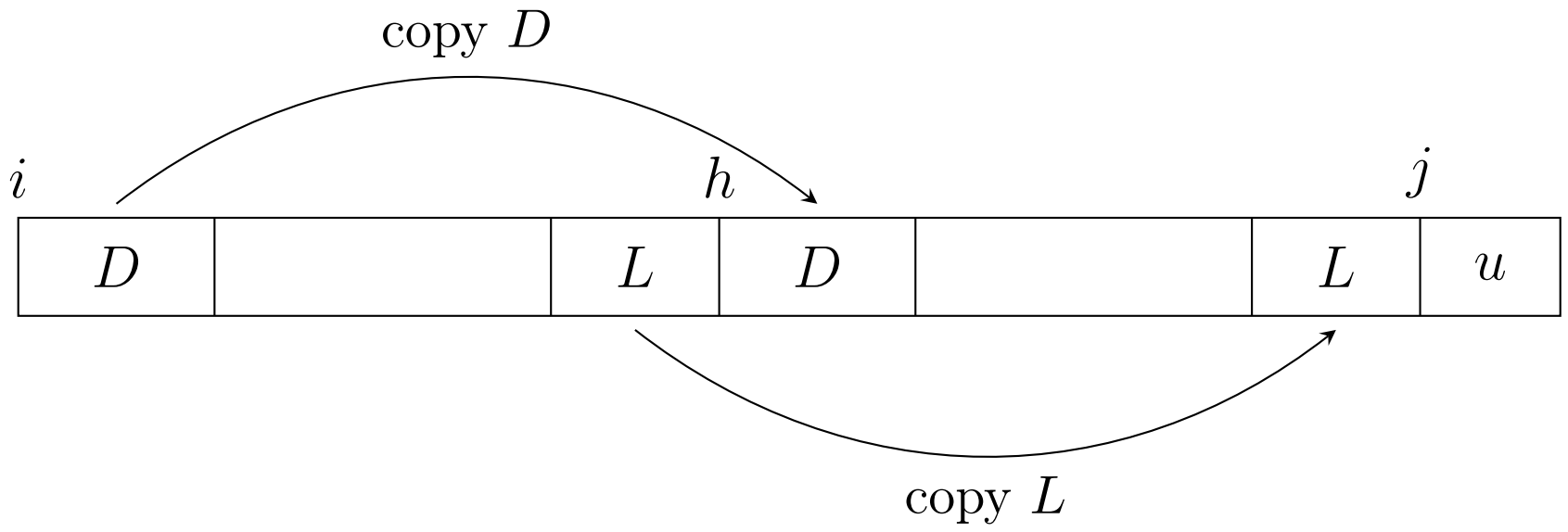
\begin{figure}
\centering
\begin{tikzpicture}[>=stealth]

  \draw (0,0) rectangle (11,.7);

  \foreach \x in {1.4,3.8,5,6.4,8.8,10}
    \draw (\x,0) -- (\x,.7);

  \foreach \x/\s in {0/i,5/h,10/j}
    \node[above] at (\x,.7) {$\s$};

  \foreach \x/\s in {.7/D,4.4/L,5.7/D,9.4/L,10.5/u}
    \node at (\x,.35) {$\s$};

  \draw[->] (.7,.8) to[bend left=38]
    node[above] {\small copy $D$} (5.7,.8);

  \draw[->] (4.4,-.1) to[bend right=38]
    node[below] {\small copy $L$} (9.4,-.1);

\end{tikzpicture}
\caption{The occurrence of $D$ at the midpoint determines the end of the first half. Equality of the halves then determines the end of the square. The occurrences of $D$ and $L$ within each half
may overlap.}
\label{longsquare}
\end{figure}

Since $|D|\le q$, the first half of the square $z[i,i+2q)$ begins with $D$, so the second half also begins with $D$ at $h$. 
This forces an occurrence of $L$ as a suffix of $z[i,i+q)$ as $|L|\le q$. Then the second half of the square $z[i,i+2q)$ ends in the
same $L$, forcing $u$ at $j$.
\end{proof}



For a nonempty factor $A$, consider
$\Occ(A)=\{i\ge0:z[i,i+|A|)=A\}$.
If $A\preceq A'$, then $\Occ(A')\subseteq\Occ(A)$.

For a set $F$ of positive integers, we say that
$\mathcal{P}_k(A, B, F)$ holds if, for every $i \in \Occ(A)$ and $j \in \Occ(B)$ with $i \leq j$, every factorization
$z[i,j)=Q_1Q_2\cdots Q_r$
into pieces satisfying $|Q_1|\in F$, has at least $k+1$
pieces, i.e., $r\geq k+1$.


The next lemma says that this property is kept when $A$ and $B$
are extended.
\begin{lemma}\label{preserve}
    Suppose $\mathcal P_k(A,B,F)$ holds. Suppose further that
$A \preceq A', B\preceq B'$.
Then $\mathcal P_k(A',B',F)$ also holds.
\end{lemma}
\begin{proof}
Since \(A'\) extends \(A\), $\Occ(A')\subseteq \Occ(A)$.
Similarly, $\Occ(B')\subseteq \Occ(B)$.
Therefore, every pair of occurrences of $A', B'$ was already a pair of occurrences of $A, B$. Thus, $\mathcal P_k(A',B',F)$ holds.
\end{proof}

We now prove one of the important results of this section.

\begin{proposition}\label{main}
    Suppose that $z$ is not ultimately periodic.
Then, for every integer $k\geq 0$ and every pair of
nonempty factors $U,V$ of $z$, there exist factors
$U',V'$ of $z$ with $U\preceq U'$ and $V\preceq V'$
such that 
$$\textup{SL}(z[i,j))>k$$
whenever $i\in\Occ(U')$, $j\in\Occ(V')$, and $i\leq j$.
\end{proposition}

\begin{proof}
    We proceed by induction on $k$.
    For $k\ge0$, consider the following assertion $\mathcal{I}_k$.

\begin{quote}
For every pair of nonempty factors $U,V$ of $z$, there are factors
$U',V'$ extending $U,V$, respectively, such that
\begin{equation}\label{eq:induction}
       \textup{SL}(z[i,j))>k
       \quad\text{for all }i\in\Occ(U'),\ j\in\Occ(V'),\ i\le j.
\end{equation}
\end{quote}

First we prove the base case, i.e., $\mathcal{I}_0$. 

Choose occurrences of $U,V$ at distinct positions $a,b$ (this is possible as $z$ is recurrent).
If $z[a,\infty)=z[b,\infty)$, then $|a-b|$ is a period of the suffix of $z$ starting at $\min\{a,b\}$, a contradiction to our assumption that $z$ is not ultimately periodic.
Hence there is $t\ge0$ with
$z_{a+t} \neq z_{b+t}$ and put $m=\max\{|U|,|V|,t+1\}$. The words
$U'=z[a,a+m)$ and $V'=z[b,b+m)$ have equal length and $U' \neq V'$. Then $U'$ and $V'$ cannot start together anywhere in $z$. Hence $j>i$
in~\eqref{eq:induction} and $\textup{SL}(z[i,j))\ge1$.

Fix $k\ge1$ and assume $\mathcal{I}_{k-1}$ holds. We now show that $\mathcal{I}_k$ also holds. 
For this, we consider the following steps:

\begin{itemize}
    \item   Step 1. Excluding long squares as first pieces.

Given $U,V$, first use $\mathcal{I}_{k-1}$ to obtain extensions $U_0, V_0$ such that
\begin{equation}\label{Assumption_for_I_{k-1}_induction}
 \textup{SL}(z[a,b)) > k-1
 \quad (\forall a \in \Occ(U_0), \forall b \in \Occ(V_0) \text{ with } a \leq b).
\end{equation}

Thus $U_0$ and $V_0$ never start together. 
Apply Lemma \ref{Occ_u_after long square} to $U_0$ and fix its
$D, M$. Start with $A_0=D$, $B_0=V_0$.
Suppose $A_0$ occurs at position $i$, and $B_0$ occurs at position $j > i$.
Consider any factorization $$z[i, j)=XX Q_2 \cdots Q_r,$$
where $|X| = q \geq M$.
The first piece is the square $XX$, whose length is $2q$.
By Lemma \ref{Occ_u_after long square}, $U_0$ occurs at position $i+2q$.
Since $U_0$ occurs at $i+2q$ and $V_0$ occurs at $j$ and $U_0$ and $V_0$ never start together, we have $i+2q < j$ and by
equation \ref{Assumption_for_I_{k-1}_induction}, $\textup{SL}(z[i+2q, j)) \geq k$.
Therefore as $z[i+2q, j)=Q_2 Q_3 \cdots Q_r$, we have $k \leq \textup{SL}(z[i+2q, j)) \leq r-1$. This gives $r \geq k+1$. 
Thus every factorization beginning with a square of root length at least $M$ requires at least $k+1$ pieces.  In other words, $\mathcal{P}_k(A_0, B_0, F_0)$ holds for $F_0 = \{ 2q : q \in \mathbb Z, q \geq M \}$.

\item  Step 2. Excluding one more length.



Suppose we have two factors $A, B$ satisfying $\mathcal{P}_k(A, B, F)$.
Let $d \geq 1$ be an integer.
Our objective is to construct extensions $A', B'$ of $A, B$, respectively, satisfying $\mathcal{P}_k(A', B', F \cup \{d\})$.

Extend $A$ to the right, if necessary, to a factor $\widetilde A$ such that $|\widetilde A| \geq d+1$. This is always possible because $z$ is infinite.
Write $\widetilde A=ST$, where $|S|=d, T \neq \lambda$.
Thus, $A \preceq ST$.
Apply Lemma \ref{lem:context} to $ST$.
We obtain an extension \(E\) of \(T\) such that
\begin{equation}\label{equation2}
E \alpha \in \textup{Fac}(z) \implies SE \alpha \in \textup{Fac}(z).
\end{equation}
for every finite word $\alpha$.
Apply $\mathcal{I}_{k-1}$ to the pair $E, B$.
We obtain extensions $E \preceq E', B \preceq B'$ such that
\begin{equation}\label{equation3}
    \textup{SL}(z[a',j))\geq k
\end{equation}
for all $a' \in \Occ(E')$ and $j \in \Occ(B')$ with $j\geq a'$.
Since $E'$ is an extension of $E$, Equation (\ref{equation2}) guarantees that $SE'$ occurs in $z$. Consider $A'=SE'$.
Since $A\preceq ST\preceq SE'=A'$, the word $A'$ is an extension of $A$.


Take any occurrence of $A'$ at position $i$ and any occurrence of $B'$ at position $j \geq i$.  
Since $|S|=d$, $E'$ occurs at position $i+d$. As $k \geq 1$, from Equation \ref{equation3}, we have $i+d \neq j$. 
Suppose we have a factorization $$z[i,j) = Q_1 Q_2 \cdots Q_r$$
with $|Q_1|=d$. Then $i+d \leq j$.
Since $A'$ begins with $S$ and $|S|=d$, we have $Q_1=S$. 
Consequently, $$z[i,j)=
\underbrace{S}_{\text{First piece}}
\underbrace{Q_2\cdots Q_r}_{\text{Starts at }i+d}.$$
Removing the first piece gives $z[i+d,j) = Q_2 \cdots Q_r$.
Since $E'$ occurs at $i+d$ and $B'$ occurs at $j$, equation \ref{equation3} gives $\textup{SL}(z[i+d,j)) \geq k$.
Therefore $k \leq \textup{SL}(z[i+d,j))\leq r-1$.

This implies $r \geq k+1$, i.e., every factorization of $z[i, j)$ beginning with a piece of length $d$ requires at least $k+1$ pieces.
Thus, $\mathcal{P}_k(A', B', \{d\})$ holds. 
We already assume that $\mathcal{P}_k(A,B,F)$ holds.
Since $A', B'$ extend $A, B$, respectively, by Lemma \ref{preserve}, $\mathcal{P}_k(A', B', F)$ holds. Therefore, 
$\mathcal{P}_k(A', B', F\cup\{d\})$ holds.

\end{itemize}

Recall that in Step $1$, we have already established $\mathcal{P}_k(A_0, B_0, F_0)$
where $F_0 = \{ 2q : q \in \mathbb Z, q \geq M \}$.
Consider $F_1 = \{ 1 \} \cup \{ 2q : 1 \leq q < M, q \in \mathbb Z \}$.

Applying the preceding construction successively to each element of $F_1$, we obtain factors $U',V'$ of $z$ extending $A_0, B_0$, respectively, such that $\mathcal{P}_k(U', V', F_0 \cup F_1)$
holds.
Moreover, we have
   $ U \preceq U_0 \preceq A_0 \preceq U' \text{ and }
    V \preceq V_0 = B_0 \preceq V'.$
Let $i \in \Occ(U')$ and $j \in \Occ(V')$ with $i\leq j$.
Since $U_0$ and $V_0$ cannot start at the same position, we have $i<j$. Hence $z[i,j)$ is
nonempty.
Consider any factorization
$$z[i, j)=Q_1 Q_2 \cdots Q_r,$$
where each $Q_h$ is a piece. 
Since $Q_1$ is either a single letter or a square, we necessarily have
$|Q_1|\in F_0\cup F_1$. 
Consequently, $\mathcal{P}_k(U', V', F_0 \cup F_1)$ implies that $ r\geq k+1$. 
Since this holds for every factorization of
$z[i,j)$ into pieces, we obtain $$\textup{SL}(z[i,j))\geq k+1>k.$$
This proves $\mathcal I_k$ and completes the
induction.
\end{proof}


\subsection{End of the proof}

Finally, we prove the main result of this section.
\begin{theorem}
Let $w$ be an infinite word. If there is an integer $P\ge 1$ such that $\textup{SL}(v) \leq P$ for all $v \in \textup{Fac}(w)$, then $w$ is ultimately periodic.
\end{theorem}
\begin{proof}
By Lemma \ref{recurrent_suffix}, $w$ has a recurrent suffix, say $z$.
Suppose that $z$ is not ultimately periodic. 
Let $U$ and $V$ be nonempty factors of $z$, and apply Proposition  \ref{main} to them with $k=P$. This gives factors $U'$ and $V'$ of $z$. Since $z$ is recurrent, there are $i \in \Occ(U')$ and $j\in \Occ(V')$ with $i\le j$. Then $\textup{SL}(z[i,j))>P$. This is a contradiction, because $z[i,j)$ is a factor of $w$. Hence $z$ is ultimately periodic. Since $z$ is a suffix of $w$, the word $w$ is also ultimately periodic.
\end{proof}

\section{Statement of AI Usage}
We were assisted by ChatGPT 6.3 Astra, which provided the initial version of the proof of Theorem \ref{Main_theorem}. 
The paper is written by the author. 
The author takes full responsibility for the content of the article.


\section*{Acknowledgements}
The author thanks Svetlana Puzynina for suggesting the notion of square length and for posing the question answered in this paper.

\bibliographystyle{abbrv}
\bibliography{ref.bib}

@book{lothaire2002algebraic,
  title={Algebraic combinatorics on words},
  author={Lothaire, Monsieur},
  volume={90},
  year={2002},
  publisher={Cambridge university press}
}

@article{mignosi1998periodicity,
  title={Periodicity and the golden ratio},
  author={Mignosi, Filippo and Restivo, Antonio and Salemi, Sergio},
  journal={Theoretical Computer Science},
  volume={204},
  number={1-2},
  pages={153--167},
  year={1998},
  publisher={Elsevier}
}

@article{karhumaki2002locally,
  title={Locally periodic versus globally periodic infinite words},
  author={Karhum{\"a}ki, Juhani and Lepist{\"o}, Arto and Plandowski, Wojciech},
  journal={Journal of Combinatorial Theory, Series A},
  volume={100},
  number={2},
  pages={250--264},
  year={2002},
  publisher={Elsevier}
}

@article{saari2010everywhere,
  title={Everywhere $\alpha$-repetitive sequences and Sturmian words},
  author={Saari, Kalle},
  journal={European Journal of Combinatorics},
  volume={31},
  number={1},
  pages={177--192},
  year={2010},
  publisher={Elsevier}
}

@article{cassaigne2017cyclic,
  title={Cyclic complexity of words},
  author={Cassaigne, Julien and Fici, Gabriele and Sciortino, Marinella and Zamboni, Luca Q},
  journal={Journal of Combinatorial Theory, Series A},
  volume={145},
  pages={36--56},
  year={2017},
  publisher={Elsevier}
}

@article{saari2014lyndon,
  title={Lyndon words and Fibonacci numbers},
  author={Saari, Kalle},
  journal={Journal of Combinatorial Theory, Series A},
  volume={121},
  pages={34--44},
  year={2014},
  publisher={Elsevier}
}

@article{fici2018anti,
  title={Anti-powers in infinite words},
  author={Fici, Gabriele and Restivo, Antonio and Silva, Manuel and Zamboni, Luca Q},
  journal={Journal of Combinatorial Theory, Series A},
  volume={157},
  pages={109--119},
  year={2018},
  publisher={Elsevier}
}

@article{frid2013palindromic,
  title={On palindromic factorization of words},
  author={Frid, Anna E and Puzynina, Svetlana and Zamboni, Luca Q},
  journal={Advances in Applied Mathematics},
  volume={50},
  number={5},
  pages={737--748},
  year={2013},
  publisher={Elsevier}
}

@article{rukavicka2026palindromic,
  title={Palindromic length of infinite aperiodic words},
  author={Rukavicka, Josef},
  journal={European Journal of Combinatorics},
  volume={131},
  pages={104237},
  year={2026},
  publisher={Elsevier}
}


\end{document}